\documentclass[11pt]{article}

\usepackage[letterpaper,margin=1in]{geometry}
\usepackage{amsmath,amssymb,amsthm,mathtools}
\usepackage{booktabs}
\usepackage{array}
\usepackage{xcolor}
\usepackage{algorithm}
\usepackage{algpseudocode}
\usepackage[hidelinks]{hyperref}

\newcommand{\R}{\mathbb{R}}
\DeclareMathOperator{\diag}{diag}

\theoremstyle{plain}
\newtheorem{theorem}{Theorem}[section]
\newtheorem{lemma}[theorem]{Lemma}
\newtheorem{proposition}[theorem]{Proposition}
\newtheorem{corollary}[theorem]{Corollary}

\theoremstyle{remark}
\newtheorem{remark}[theorem]{Remark}

\newtheorem{example}[theorem]{Example}

\theoremstyle{definition}
\newtheorem{definition}[theorem]{Definition}
\newtheorem{assumption}[theorem]{Assumption}

\title{On the dissipation of implicit Runge--Kutta methods}
\author{Sreeram Shankar\\
Oden Institute for Computational Engineering and Sciences\\
and Department of Aerospace Engineering and Engineering Mechanics\\
The University of Texas at Austin\\
\texttt{sreeramshankar08@utexas.edu}}
\date{}

\begin{document}
\maketitle

\begin{abstract}
The dissipation of implicit Runge--Kutta methods is studied through the $W$-transformation of Hairer and Wanner.
For transformed matrices consisting of a diagonal part and a skew-symmetric tridiagonal part, a class that includes the classical Gauss--Legendre, Radau IIA and Lobatto IIIC methods, an exact formula is derived for the dissipation polynomial.
The formula shows how the entries of the transformed matrix determine the order and the dissipation of the method.
The transfer functions of upwind SBP-SAT elements, including discontinuous Galerkin and DGSEM elements, are shown to be stability functions of associated Runge--Kutta methods of this class, so the same characterization applies in space.
The structure is then used to construct a family of maximally flat methods, Butterworth Runge--Kutta, which attain the largest damping order at infinity for a given order, and to parametrize methods by their spectral radius at infinity $\rho_\infty$, recovering the one-parameter family between Gauss and Radau IIA and extending it to Lobatto IIIC and Butterworth Runge--Kutta.
\end{abstract}



\section{Introduction and overview}
\label{sec:intro}

Implicit Runge--Kutta methods are standard for time integration of stiff problems.
Classic families of fully implicit Runge--Kutta methods, including the Gauss--Legendre, Radau IA/IIA and Lobatto IIIA/IIIB/IIIC methods, have stability functions given by Pad\'e approximants of the exponential~\cite{ehle1969,wanner1978,hairer1996}.
These methods can be distinguished by their dissipation of eigenmodes.
Gauss--Legendre methods, and others with diagonal Pad\'e stability functions, are non-dissipative and preserve the amplitude of every mode.
L-stable methods such as Radau IIA and Lobatto IIIC damp every nonzero frequency and remove the stiffest modes in a single step, which is why they are popular for very stiff problems.
The damping of a method is described by the E-polynomial of the stability function~\cite[Sec.~IV.3]{hairer1996}, which we refer to as the dissipation polynomial.

The structure of implicit Runge--Kutta methods is usually studied through the $W$-transformation of Hairer and Wanner~\cite{hairer1981,hairer1996}, which expresses the coefficient matrix in the basis of polynomials orthonormal for the quadrature of the method.
For quadratures of sufficiently high degree, such as Gauss and Radau, this basis consists of the shifted Legendre polynomials.
It can be regarded as a modal representation of the Butcher tableau, which is a nodal representation.
In this basis, order conditions and algebraic stability~\cite{burrage1979} become conditions on the transformed matrix, and the algebraically stable realizations of a prescribed stability function have been characterized~\cite{hairer1984}.

A second line of work concerns summation-by-parts operators with simultaneous approximation terms (SBP-SAT), which mimic integration by parts discretely and impose boundary or initial data weakly~\cite{svard2014,fernandez2014}.
Applied in time, SBP-SAT discretizations are implicit Runge--Kutta methods~\cite{nordstrom2013,lundquist2014,boom2015}, and they include Radau IIA and Lobatto IIIC~\cite{boom2015}.
Discontinuous Galerkin (DG) methods in time are likewise equivalent to Radau IIA for linear problems~\cite{lesaint1974,delfour1981}, and the DG spectral element method (DGSEM) is an SBP-SAT method~\cite{gassner2013}.
In space, the dispersion and dissipation of upwind DG are governed by the same Pad\'e approximants~\cite{ainsworth2004,krivodonova2013}.

This paper connects these results through the $W$-transformation, with particular emphasis on dissipation.
We study transformed matrices with a skew-symmetric tridiagonal part and a diagonal part, and derive an exact formula for the dissipation polynomial.
It shows that only the diagonal part of this matrix is responsible for dissipation, that each diagonal entry damps from a frequency power fixed by its position, and that the method is ``maximally flat'' precisely when the only nonzero diagonal entry is the last one.
We additionally show that the order of the method is determined by the leading entries of the transformed matrix, while its dissipation is determined by the diagonal part, whose nonnegativity is equivalent to algebraic stability.
The same matrices arise as inverses of upwind SBP-SAT element operators, recovering Radau IIA from DG and Lobatto IIIC from DGSEM, identifying the upwind SAT as the source of their dissipation, and extending the spatial dispersion analysis of~\cite{krivodonova2013} to SBP-SAT elements through the dissipation polynomial of the associated time integrator.
The structure is then used for design of proposed methods: Butterworth Runge--Kutta methods $\mathrm{Butterworth}(r,s)$, which are maximally flat with the largest damping order their order allows, and families parameterized by the spectral radius at infinity $\rho_\infty$, recovering the classical Gauss--Radau family~\cite[Sec.~IV.5]{hairer1996} and extending it to Lobatto IIIC and $\mathrm{Butterworth}$.

Section~\ref{sec:prelim} recalls the $W$-transformation and fixes notation, Section~\ref{sec:diss} derives the dissipation polynomial, Section~\ref{sec:dg} establishes the equivalence with SBP-SAT elements, Section~\ref{sec:optimal} constructs the $\mathrm{Butterworth}$ methods, and Section~\ref{sec:rho} constructs families parameterized by $\rho_\infty$.

\section{Preliminaries}
\label{sec:prelim}

\subsection{Stability functions and the E-polynomial}

An $s$-stage Runge--Kutta method $(A,b,c)$ with $c=A\mathbf 1$ applied to $y'=\lambda y$ gives $y_{n+1}=R(z)y_n$, $z=h\lambda$, with
\[
R(z)=1+z\,b^{T}(I-zA)^{-1}\mathbf 1=\frac{P(z)}{Q(z)},\qquad P(0)=Q(0)=1 .
\]
Throughout we assume $b_i>0$ and distinct nodes $c_i$ for $i=1,\dots,s$, and write $B=\diag(b)$. The method has order $p$ if $R(z)-e^{z}=O(z^{p+1})$.
For $\lambda=i\omega$, $\omega\in\R$, we write $\nu=h\omega$ for the frequency per step.
The E-polynomial~\cite[Sec.~IV.3]{hairer1996}
\[
E(\nu)=|Q(i\nu)|^{2}-|P(i\nu)|^{2},\qquad 1-|R(i\nu)|^{2}=\frac{E(\nu)}{|Q(i\nu)|^{2}},
\]
is even, and $R$ is A-stable if and only if $E\ge0$ on $\mathbb R$ and $Q$ has no zeros in the left half-plane~\cite[Sec.~IV.3]{hairer1996}.
Since $|e^{i\nu}|=1$, $E(\nu)$ measures the amplitude lost per step by a mode of frequency $\nu$, and we refer to it as the \emph{dissipation polynomial}.
Since $E$ is even, a method of order $p$ has $E(\nu)=O(\nu^{2\lceil (p+1)/2\rceil})$, $\deg E\le2s$, and L-stability, $R(\infty)=0$, is equivalent to $\deg P<\deg Q$. The methods with $E\equiv0$, such as Gauss--Legendre, are non-dissipative.

\subsection{\texorpdfstring{The $W$-transformation}{The W-transformation}}

Let $p_0,\dots,p_{s-1}$, with $\deg p_k=k$ for $k=0,\dots,s-1$, be orthonormal with respect to $\langle f,g\rangle_b=\sum_{i=1}^{s}b_if(c_i)g(c_i)$, and let $W_{ik}=p_{k-1}(c_i)$ for $i,k=1,\dots,s$, so that $W^{T}BW=I$, $W\mathbf e_1=\mathbf 1$ and $W^{T}b=\mathbf e_1$.
If the quadrature is exact to degree $2s-2$, then $p_k=\hat p_k$, the shifted orthonormal Legendre polynomials $\hat p_k(x)=\sqrt{2k+1}\,P_k(2x-1)$ on $[0,1]$.
The $W$-transformation~\cite{hairer1981,hairer1996} is
\[
X=W^{-1}AW=W^{T}BAW ,
\]
the matrix of $A$ in the modal basis $\{p_k\}_{k=0}^{s-1}$, so that column $k$ of $X$ ($k=1,\dots,s$) holds the coefficients of the discrete integral of $p_{k-1}$.
Thus $W$ maps modal coefficients to nodal values, and $X$ is similar to $A$, with the same eigenvalues and denominator $Q$. Since $W$ depends only on the quadrature, methods sharing quadrature, such as Lobatto IIIA, IIIB and IIIC, differ only in $X$.
Since $W\mathbf e_1=\mathbf 1$ and $W^{T}b=\mathbf e_1$,
\begin{equation}\label{eq:RX}
R(z)=1+z\,\mathbf e_1^{T}(I-zX)^{-1}\mathbf e_1,\qquad
Q(z)=\det(I-zX),\qquad
P(z)=\det\big(I-z(X-\mathbf e_1\mathbf e_1^{T})\big),
\end{equation}
the last by the matrix determinant lemma.
The method is algebraically stable~\cite{burrage1979} if and only if
\[
N:=X+X^{T}-\mathbf e_1\mathbf e_1^{T}\succeq0,
\]
since $BA+A^{T}B-bb^{T}=BWNW^{T}B$~\cite[Sec.~IV.12]{hairer1996}.

\emph{Exact integration.}
On one step, $y'=\lambda y$ is equivalent to the Volterra integral equation
\[
y(t_n+xh)=y_n+z\,(\mathcal Jy)(x),\qquad (\mathcal Jg)(x)=\int_0^x g(\sigma)\,d\sigma,\quad x\in[0,1],
\]
and a Runge--Kutta method replaces $\mathcal J$ by the discrete integration operator $A$ acting on nodal values.
In the Legendre basis, $\mathcal J\hat p_0=\frac12\hat p_0+\xi_1^\infty\hat p_1$ and $\mathcal J\hat p_k=\xi_{k+1}^\infty\hat p_{k+1}-\xi_k^\infty\hat p_{k-1}$ for $k\ge1$, with
\[
\xi_k^\infty=\frac{1}{2\sqrt{4k^{2}-1}},\qquad k\ge1,
\]
so $\mathcal J$ is represented by the infinite matrix $X_\infty=\frac12\mathbf e_1\mathbf e_1^{T}+K_\infty$, with $K_\infty$ skew-symmetric and tridiagonal.
Integration by parts, $\langle\mathcal Jf,g\rangle+\langle f,\mathcal Jg\rangle=\big(\int_0^1f\big)\big(\int_0^1g\big)$, gives $X_\infty+X_\infty^{T}=\mathbf e_1\mathbf e_1^{T}$, so exact integration has $N=0$; moreover $\mathbf e_1^{T}X_\infty^{k}\mathbf e_1=\int_0^1 x^{k}/k!\,dx=1/(k+1)!$, so~\eqref{eq:RX} with $X_\infty$ reproduces $e^{z}$.
Truncating $X_\infty$ to its leading $s\times s$ section (Galerkin projection of $\mathcal J$ onto $\mathbb P_{s-1}$) yields the transformed matrix of the $s$-stage Gauss--Legendre method~\cite[Sec.~IV.5]{hairer1996}, consistent with equivalence of Gauss collocation and continuous Galerkin time stepping~\cite{hulme1972}.
The simplifying assumptions correspond to agreement of leading columns and rows of $X$ with $X_\infty$~\cite[Thm.~IV.5.11]{hairer1996}, and exact integration is non-dissipative because $N=0$.

\subsection{SBP-SAT discretizations in time and space}

Let $(c,b)$ be a quadrature on $[0,1]$ with $b_i>0$ for $i=1,\dots,s$, exact to degree $2s-3$, let $D_x$ be the differentiation matrix of the interpolant on the nodes, and let $t_0,t_1\in\mathbb R^{s}$ evaluate the interpolant at $x=0$ and $x=1$.
Then $D_x$ is a (generalized) SBP operator with norm $B$~\cite{svard2014,fernandez2014}:
\[
BD_x+D_x^{T}B=t_1t_1^{T}-t_0t_0^{T}.
\]
This is the discrete form of $\int_0^1 uv'+\int_0^1u'v=u(1)v(1)-u(0)v(0)$, and it holds because $(uv)'$ has degree at most $2s-3$ for $u,v\in\mathbb P_{s-1}$.
\emph{In time}~\cite{nordstrom2013,lundquist2014,boom2015}, the step $y_n\mapsto y_{n+1}$ for $y'=\lambda y$, with the initial value imposed weakly by a SAT, reads
\[
D_xu=z\,u-B^{-1}t_0\,(t_0^{T}u-y_n),\qquad y_{n+1}=t_1^{T}u ,
\]
which is an implicit Runge--Kutta method. With Radau quadrature this is Radau IIA, with Gauss quadrature an L-stable method of order $2s-1$ that shares the transformed matrix of Radau IIA, and with Lobatto quadrature (DGSEM in time) it is Lobatto IIIC~\cite{boom2015}.
The penalty imposes the initial value only through $t_0$, which is the upwind choice in time where information enters at $t_n$ and leaves at $t_{n+1}$.

\emph{In space}, the upwind DG/SBP-SAT discretization of $u_t+au_x=0$ on an element of width $h$ with inflow value $u_{\mathrm{in}}$ is
\[
u_t=-\frac ah\Big(D_xu+B^{-1}t_0\,(t_0^{T}u-u_{\mathrm{in}})\Big).
\]
For a quadrature exact to degree at least $2s-2$, such as the $s$-point Gauss or Radau rules, the element integrals are evaluated without error and this is the standard upwind DG method. With the $s$-point Lobatto rule and collocated nodes it is DGSEM~\cite{gassner2013}, in which the mass matrix of the top basis polynomial is under-integrated.
Writing $u=W\hat u$, both are governed by the modal element operator
\[
G=W^{T}B\big(D_x+B^{-1}t_0t_0^{T}\big)W,\qquad
G_{ij}=\langle p_{i-1},p_{j-1}'\rangle_b+p_{i-1}(0)\,p_{j-1}(0),\quad i,j=1,\dots,s,
\]
where $W^{T}t_0=\boldsymbol p(0)$ with $\boldsymbol p=(p_0,\dots,p_{s-1})^{T}$.
Then
\[
G+G^{T}=\boldsymbol p(0)\boldsymbol p(0)^{T}+\boldsymbol p(1)\boldsymbol p(1)^{T},
\]
and $G\mathbf e_1=\boldsymbol p(0)$, $\mathbf e_1^{T}G=\boldsymbol p(1)^{T}$.

\subsection{Standing assumption}

\begin{assumption}\label{ass}
$X=\frac12\mathbf e_1\mathbf e_1^{T}+D+K$ with $D=\diag(d_1,\dots,d_s)$ and $K$ skew-symmetric and tridiagonal with subdiagonal entries $\xi_k>0$ for $k=1,\dots,s-1$.
\end{assumption}

Written out, a transformed matrix satisfying Assumption~\ref{ass} has the form
\[
X=\begin{pmatrix}
\frac12+d_1 & -\xi_1 & & & \\
\xi_1 & d_2 & -\xi_2 & & \\
 & \xi_2 & d_3 & \ddots & \\
 & & \ddots & \ddots & -\xi_{s-1}\\
 & & & \xi_{s-1} & d_s
\end{pmatrix},
\]
with the diagonal entries $d_k$, $k=1,\dots,s$, and the off-diagonal entries $\pm\xi_k$, $k=1,\dots,s-1$, which couple $p_{k-1}$ and $p_k$.
Exact integration corresponds to $d_k=0$ and $\xi_k=\xi_k^\infty$.
Then $N=2D$, so the method is algebraically stable if and only if $D\succeq0$, and Gauss--Legendre satisfies Assumption~\ref{ass} with $D=0$.
Under Assumption~\ref{ass} with $D\succeq0$, $E\equiv0$ holds if and only if $N=0$ (Theorem~\ref{thm:E}).
Assumption~\ref{ass} is natural for methods built on orthogonal polynomials, whose three-term recurrence makes $X$ tridiagonal. It is satisfied by Gauss--Legendre, Radau IIA and Lobatto IIIC (Section~\ref{sec:dg}).
It excludes methods whose symmetric part is not diagonal, such as the two-stage Lobatto IIIA method, for which $X=\begin{pmatrix}\frac12&0\\\frac12&0\end{pmatrix}$ and $N$ is indefinite.
For each $k=1,\dots,s-1$ let $X^{(k)}$ be the bottom-right $(s-k)\times(s-k)$ corner of $X$ (rows and columns $k+1,\dots,s$), and set $Q_k^\sharp(z)=\det(I-zX^{(k)})$, with $Q_s^\sharp\equiv1$; for example, $Q_{s-1}^\sharp(z)=1-d_sz$.

\section{The dissipation polynomial}
\label{sec:diss}

The goal of this section is to write the dissipation as a sum of contributions from the basis polynomials $p_0,\dots,p_{s-1}$, each given by entries of $X$.
We represent one step by the modal coefficients of its stages, write the amplitude loss as a quadratic form in this vector, and compute each modal weight from $X$.

\subsection{The modal stage vector}
\label{sec:diss-modal}

For $y'=\lambda y$, the stage vector $Y\in\mathbb C^{s}$ satisfies $Y=y_n\mathbf 1+zAY$.
Its entries are the nodal values of a unique polynomial of degree less than $s$, the \emph{stage polynomial}, which is the method's approximation of the solution over the step.
Writing $Y=W\hat Y$, the entry $\hat Y_k$ is the coefficient of $p_{k-1}$.
Since $W^{-1}\mathbf 1=\mathbf e_1$, the stage equations become $\hat Y=y_n\mathbf e_1+zX\hat Y$.

\begin{definition}\label{def:modal}
The \emph{modal stage vector} is $v(z)=(I-zX)^{-1}\mathbf e_1$, so that $\hat Y=y_n\,v(z)$. For $k=1,\dots,s$, its component $v_k(z)$ is the weight of $p_{k-1}$ in the stage polynomial per unit initial value.
\end{definition}

The modal stage vector describes how one step distributes the solution over polynomials of increasing degree, from the mean ($v_1$) to the most oscillatory component ($v_s$). It depends only on $X$, so all results of this section are properties of the transformed matrix alone.

Since $W^{T}b=\mathbf e_1$, the update uses only the first component, the quadrature mean of the stage polynomial, so $R(z)=1+z\,v_1(z)$ as in~\eqref{eq:RX}.
Through the coupled system $v=\mathbf e_1+zXv$, however, $v_1$ depends on every component.
Expanding $|R|^{2}=|1+zv_1|^{2}$ with this system gives the discrete energy balance
\begin{equation}\label{eq:energy}
|R(z)|^{2}=1+2\operatorname{Re}z\,\|v\|^{2}-|z|^{2}\,v^{*}Nv ,
\end{equation}
in which $2\operatorname{Re}z\,\|v\|^{2}$ is the change due to the problem and $-|z|^{2}v^{*}Nv$ change due to the method~\cite[Sec.~IV.12]{hairer1996}.

\begin{definition}\label{def:loss}
The \emph{amplitude loss} at $\nu\in\R$ is $\delta(\nu)=1-|R(i\nu)|^{2}$, the relative decrease of $|y_n|^{2}$ over one step.
\end{definition}

A non-dissipative method has $\delta\equiv0$, while $\delta(\nu)$ close to $1$ means that oscillations of frequency $\nu$ are almost entirely removed in one step.
By the definition of $E$ and~\eqref{eq:energy} with $z=i\nu$,
\begin{equation}\label{eq:delta}
\delta(\nu)=\frac{E(\nu)}{|Q(i\nu)|^{2}}=\nu^{2}\,v(i\nu)^{*}N\,v(i\nu).
\end{equation}
Since $Q(0)=1$, the lowest-order term of $E$ determines the amplitude loss at small $|\nu|$ (small frequencies).

\subsection{Splitting the amplitude loss by basis polynomial}
\label{sec:diss-split}

Under Assumption~\ref{ass}, $N=2D$, since $K+K^{T}=0$, and~\eqref{eq:delta} becomes
\begin{equation}\label{eq:split}
\delta(\nu)=2\nu^{2}\sum_{k=1}^{s}d_k\,|v_k(i\nu)|^{2}.
\end{equation}
The amplitude loss thus splits into one term per basis polynomial, the diagonal entry $d_k$ times the squared modal weight $|v_k|^{2}$ of $p_{k-1}$, so a method dissipates only through the components of its stages that carry a nonzero diagonal entry.
The off-diagonal entries $\xi_k$ do not appear in~\eqref{eq:split}, but they determine the weights $v_k$, and hence how strongly each diagonal entry acts.
For $s=1$, the implicit midpoint rule ($d_1=0$) has $\delta\equiv0$, and backward Euler ($d_1=\frac12$) has $\delta(\nu)=\nu^{2}/(1+\nu^{2})$.

\subsection{The dissipation polynomial}
\label{sec:diss-E}

For tridiagonal $X$, the cofactor expansion of the first column of $(I-zX)^{-1}$ gives
\begin{equation}\label{eq:vk}
Q(z)\,v_k(z)=z^{k-1}\,\xi_1\cdots\xi_{k-1}\,Q_k^\sharp(z),\qquad k=1,\dots,s,
\end{equation}
since the subdiagonal entries of $I-zX$ are $-zX_{j+1,j}=-z\xi_j$ and the $(k,1)$ cofactor contributes $(-1)^{k-1}$, so the signs cancel.
Thus the weight of $p_{k-1}$ carries one factor $z\xi_j$ for each $j=1,\dots,k-1$.
Since $Q_k^\sharp(0)=1$, $v_k(i\nu)=O(|\nu|^{k-1})$ as $\nu\to0$.
Substituting~\eqref{eq:vk} into~\eqref{eq:split} and multiplying by $|Q(i\nu)|^{2}$ gives the main result of this section.

\begin{theorem}\label{thm:E}
Under Assumption~\ref{ass},
\[
E(\nu)=2\sum_{k=1}^{s}d_k\,(\xi_1\cdots\xi_{k-1})^{2}\,\nu^{2k}\,\big|Q_k^\sharp(i\nu)\big|^{2}.
\]
If $D\succeq0$ and $d_m$ is the first nonzero diagonal entry, then $E(\nu)=2d_m(\xi_1\cdots\xi_{m-1})^{2}\nu^{2m}+O(\nu^{2m+2})$ as $\nu\to0$.
\end{theorem}

For $D\succeq0$, each term is a polynomial in $\nu^{2}$ with nonnegative coefficients beginning at $\nu^{2k}$, so the lowest-order terms cannot cancel.
The position of a diagonal entry therefore fixes the order at which it dissipates: $d_k>0$ affects $\delta$ only from the order $\nu^{2k}$.

\subsection{Maximal flatness}
\label{sec:diss-flat}

Since $\deg E\le2s$, the amplitude loss at small $|\nu|$ begins no later than order $\nu^{2s}$.

\begin{definition}\label{def:flat}
A method is \emph{maximally flat} if $E(\nu)=\kappa \nu^{2s}$ with $\kappa>0$.
\end{definition}

In practice, a maximally flat method leaves well-resolved oscillations essentially undamped and concentrates its damping on oscillations that are poorly resolved by the step, at the top of the frequency spectrum.

\begin{corollary}\label{cor:flat}
Under Assumption~\ref{ass} with $D\succeq0$, the method is maximally flat if and only if $d_1=\cdots=d_{s-1}=0<d_s$. In that case
\[
E(\nu)=2d_s\,(\xi_1\cdots\xi_{s-1})^{2}\,\nu^{2s},\qquad
|R(i\nu)|^{2}=\frac{|P(i\nu)|^{2}}{|P(i\nu)|^{2}+E(\nu)} .
\]
\end{corollary}

Maximal flatness is thus achieved by damping only the highest-degree component of the stage polynomial, the last to be excited as the frequency increases, and $E$ reduces to a single monomial determined by $d_s$ and the product of all off-diagonal entries.
At large $|\nu|$, the second formula gives $\delta(\nu)\to1$ if and only if $\deg P<s$; that is, if and only if the method is L-stable. 

\begin{remark}\label{rem:butterworth}
For $P\equiv1$, Corollary~\ref{cor:flat} gives $|R(i\nu)|^{2}=1/(1+\kappa \nu^{2s})$, the squared response of a Butterworth filter of order $s$~\cite{butterworth1930}, whose defining property is this maximal flatness.
Such filters are realized by lossless ladder networks with single resistive termination~\cite{cauer1958}, the analogue of Assumption~\ref{ass} with $D=d_s\mathbf e_s\mathbf e_s^{T}$.
\end{remark}

\subsection{Order and dissipation}
\label{sec:diss-order}

By~\eqref{eq:RX}, the Taylor coefficients of $R$ are the moments $\mathbf e_1^{T}X^{k}\mathbf e_1$.
For tridiagonal $X$, the $k$-th moment involves only entries $X_{ij}$ with $i,j\le\lfloor k/2\rfloor+1$.

\begin{proposition}\label{prop:order}
Under Assumption~\ref{ass}, if $\xi_k=\xi_k^\infty$ for $k=1,\dots,r-1$ and $d_k=0$ for $k=1,\dots,r$, then the method has order at least $2r$.
A maximally flat method of this form therefore has $s\ge r+1$.
\end{proposition}

Under these conditions the leading $r\times r$ block of $X$ coincides with that of $X_\infty$, so $\mathbf e_1^{T}X^{k}\mathbf e_1=1/(k+1)!$ for $k\le2r-1$, in line with~\cite[Thm.~IV.5.11]{hairer1996}.
The order is therefore determined by the leading block of $X$, and dissipation by the diagonal entries beyond it, whose nonnegativity is algebraic stability.

\subsection{Example: three-stage Radau IIA and Lobatto IIIC}
\label{sec:diss-example}

For $s=3$, the transformed matrices of Radau IIA and Lobatto IIIC are~\cite[Sec.~IV.5]{hairer1996}
\[
X_{\mathrm{IIA}}=\begin{pmatrix}
\frac12 & -\frac{\sqrt3}{6} & 0\\[2pt]
\frac{\sqrt3}{6} & 0 & -\frac{\sqrt{15}}{30}\\[2pt]
0 & \frac{\sqrt{15}}{30} & \frac1{10}
\end{pmatrix},\qquad
X_{\mathrm{IIIC}}=\begin{pmatrix}
\frac12 & -\frac{\sqrt3}{6} & 0\\[2pt]
\frac{\sqrt3}{6} & 0 & -\frac{\sqrt6}{12}\\[2pt]
0 & \frac{\sqrt6}{12} & \frac14
\end{pmatrix}.
\]
Both have a single nonzero diagonal entry $d_3$, equal to $\frac1{10}$ and $\frac14$, so both are maximally flat by Corollary~\ref{cor:flat}.
Both share $\xi_1=\xi_1^\infty$, and Proposition~\ref{prop:order} with $r=2$ gives order at least $4$; Radau IIA, which also has $\xi_2=\xi_2^\infty$, attains order $5$.
Their stability functions are the $[2/3]$ and $[1/3]$ Pad\'e approximants
\[
R_{\mathrm{IIA}}(z)=\frac{1+\frac25z+\frac1{20}z^{2}}{1-\frac35z+\frac3{20}z^{2}-\frac1{60}z^{3}},\qquad
R_{\mathrm{IIIC}}(z)=\frac{1+\frac14z}{1-\frac34z+\frac14z^{2}-\frac1{24}z^{3}},
\]
and Corollary~\ref{cor:flat} gives
\[
E_{\mathrm{IIA}}(\nu)=2\cdot\tfrac1{10}\cdot\bigl(\tfrac{\sqrt3}{6}\cdot\tfrac{\sqrt{15}}{30}\bigr)^{2}\nu^{6}=\frac{\nu^{6}}{3600},\qquad
E_{\mathrm{IIIC}}(\nu)=2\cdot\tfrac14\cdot\bigl(\tfrac{\sqrt3}{6}\cdot\tfrac{\sqrt6}{12}\bigr)^{2}\nu^{6}=\frac{\nu^{6}}{576},
\]
in agreement with $|Q(i\nu)|^{2}-|P(i\nu)|^{2}$.
Lobatto IIIC dissipates more at small $|\nu|$ because both its diagonal entry and its last off-diagonal entry are larger.
Section~\ref{sec:dg} shows that these matrices are inverses of the DG and DGSEM element operators, which explains why only the last diagonal entry is nonzero.

\section{Equivalence with SBP-SAT elements}
\label{sec:dg}

This section shows that upwind SBP-SAT elements produce transformed matrices of exactly the form studied in Section~\ref{sec:diss}.
We first show that the inverse of the modal element operator satisfies Assumption~\ref{ass} with a single nonzero diagonal entry (Section~\ref{sec:dg-structure}).
DG and DGSEM are then the cases of Gauss-type and Lobatto quadrature (Section~\ref{sec:dg-cases}), illustrated for $s=3$ (Section~\ref{sec:dg-example}).
Finally, we show that the same matrix is the transformed matrix of the SBP-SAT time integrator and determines the dispersion relation of the element in space (Section~\ref{sec:dg-irk}).

\subsection{Structure of the inverse element operator}
\label{sec:dg-structure}

We use the notation of Section~\ref{sec:prelim}: $p_k$ are orthonormal for the quadrature $(c,b)$, which is exact to degree $2s-3$, $\hat p_k$ are shifted Legendre polynomials, $\boldsymbol p(0)$ and $\boldsymbol p(1)$ are the basis values at the inflow and outflow boundaries, and $G$ is the modal element operator with its identities from Section~\ref{sec:prelim}.
For every $u\in\mathbb P_{s-1}$ with coefficient vector $\hat u$ in basis $\{p_k\}$, the definition of $G$ gives
\begin{equation}\label{eq:Gu}
G\hat u=\big(\langle p_{i-1},u'\rangle_b\big)_{i=1}^{s}+u(0)\,\boldsymbol p(0),
\end{equation}
so $G$ maps $u$ to the coefficients of its derivative plus the upwind penalty at the inflow.
By the SBP property, $G\hat u=0$ forces $u(0)=u(1)=0$ and then $u'=0$, so $G$ is invertible.
Although $G$ is a spatial operator, $G^{-1}$ is also the transformed matrix of a Runge--Kutta method, the SBP-SAT time integrator built from the same element (Section~\ref{sec:dg-irk}).
We call it the Runge--Kutta method associated with the element, and refer to its algebraic stability, dissipation polynomial and maximal flatness as those of the element.
In space, its stability function is the transfer function of the element, the map from inflow to outflow value~\eqref{eq:RG}.

Since the quadrature is exact to degree $2s-3$, the discrete and continuous inner products agree on products of degree at most $2s-3$.
Hence $p_k=\hat p_k$ for $k\le s-2$, and only the top basis polynomial can differ: $\hat p_{s-1}=\tau\,p_{s-1}$.
Two quantities of the quadrature enter the result,
\[
\tau=\langle p_{s-1},\hat p_{s-1}\rangle_b>0,\qquad \rho=p_{s-1}(1),
\]
where $\tau=1$ exactly when $p_{s-1}=\hat p_{s-1}$.

\begin{theorem}\label{thm:element}
The matrix $X=G^{-1}$ satisfies Assumption~\ref{ass} with
\[
\xi_k=\xi_k^\infty\ (k=1,\dots,s-2),\qquad \xi_{s-1}=\tau\,\xi_{s-1}^\infty,\qquad D=d\,\mathbf e_s\mathbf e_s^{T},\quad d=\frac{1}{2\rho^{2}} .
\]
In particular, $N=X+X^{T}-\mathbf e_1\mathbf e_1^{T}=2d\,\mathbf e_s\mathbf e_s^{T}$, and the associated Runge--Kutta method is algebraically stable and maximally flat.
\end{theorem}

\begin{proof}
\emph{The first $s-1$ columns.}
For $j=1,\dots,s-1$, the polynomial $u=\mathcal Jp_{j-1}$ has degree $j\le s-1$, $u(0)=0$ and $u'=p_{j-1}$, so $G\hat u=\mathbf e_j$ by~\eqref{eq:Gu}.
Column $j$ of $X$ is therefore the coefficient vector of $\mathcal Jp_{j-1}$ in the basis $\{p_k\}$.
Since $p_k=\hat p_k$ for $k\le s-2$ and $\hat p_{s-1}=\tau p_{s-1}$, the expansion of $\mathcal J\hat p_{j-1}$ in Section~\ref{sec:prelim} shows that these columns coincide with those of $X_\infty$, except that the entry $(s,s-1)$ equals $\tau\xi_{s-1}^\infty$.
In particular $X_{jj}=\frac12\delta_{j1}$ for $j\le s-1$.

\emph{The symmetric part has rank one.}
Since $G\mathbf e_1=\boldsymbol p(0)$ gives $X\boldsymbol p(0)=\mathbf e_1$, the SBP property yields
\[
X+X^{T}=X(G+G^{T})X^{T}=\mathbf e_1\mathbf e_1^{T}+qq^{T},\qquad q=X\boldsymbol p(1)\neq0,
\]
so $N=qq^{T}$.
By the first step $N_{jj}=0$ for $j\le s-1$, hence $q_j=0$ for $j\le s-1$ and $N=q_s^{2}\,\mathbf e_s\mathbf e_s^{T}$.
Thus $X$ is skew-symmetric apart from its $(1,1)$ and $(s,s)$ entries, tridiagonal because its first $s-1$ columns are, and $d=X_{ss}=q_s^{2}/2>0$.

\emph{The value of $d$.}
From $\mathbf e_1^{T}G=\boldsymbol p(1)^{T}$ we have $\boldsymbol p(1)^{T}X=\mathbf e_1^{T}$.
Its last component reads as $-p_{s-2}(1)\,\xi_{s-1}+\rho\,d=0$, using $X_{s-1,s}=-\xi_{s-1}$ from the previous step.
Hence $q_s=\mathbf e_s^{T}X\boldsymbol p(1)=\xi_{s-1}p_{s-2}(1)+d\rho=2d\rho$, and $d=q_s^{2}/2=2d^{2}\rho^{2}$ gives $d=1/(2\rho^{2})$.
The maximal flatness follows from Corollary~\ref{cor:flat}.
\end{proof}

The upwind SAT therefore accounts for the entire symmetric part of $X$ beyond exact integration.
It contributes the rank-one term $qq^{T}$, which sits on the last basis polynomial, and its size is fixed by the value $\rho=p_{s-1}(1)$ of that polynomial at the outflow boundary.
All other entries of $X$ are those of exact integration, except the factor $\tau$ in the last coupling, which measures how far the quadrature is from integrating $\hat p_{s-1}^{2}$ exactly.
In particular, the dissipation of an upwind element is the result of the single penalty term at the inflow.

\subsection{DG and DGSEM}
\label{sec:dg-cases}

\begin{corollary}\label{cor:dg}
\emph{(i)} For a quadrature exact to degree $2s-2$, as in standard DG with the $s$-point Gauss or Radau quadrature, $\tau=1$ and $\rho^{2}=\hat p_{s-1}(1)^{2}=2s-1$, so
\[
\xi_k=\xi_k^\infty\ (k=1,\dots,s-1),\qquad d=\frac{1}{2(2s-1)},
\]
which is the transformed matrix of the $s$-stage Radau IIA method~\cite[Sec.~IV.5]{hairer1996}.

\emph{(ii)} For $s$-point Gauss--Lobatto quadrature (DGSEM), $\langle\hat p_{s-1},\hat p_{s-1}\rangle_b=\frac{2s-1}{s-1}$~\cite{canuto2006}, so $\tau^{2}=\frac{2s-1}{s-1}$ and $\rho^{2}=\hat p_{s-1}(1)^{2}/\tau^{2}=s-1$.
Hence
\[
\xi_k=\xi_k^\infty\ (k=1,\dots,s-2),\qquad \xi_{s-1}=\frac{1}{2\sqrt{(2s-3)(s-1)}},\qquad d=\frac{1}{2(s-1)},
\]
which is the transformed matrix of the $s$-stage Lobatto IIIC method~\cite[Sec.~IV.5]{hairer1996}.
\end{corollary}

Both cases follow from Theorem~\ref{thm:element}.
By Corollary~\ref{cor:flat}, the methods associated with DG and DGSEM, Radau IIA and Lobatto IIIC, are maximally flat with $E(\nu)=\kappa \nu^{2s}$, $\kappa=2d\,\xi_1^{2}\cdots\xi_{s-1}^{2}$.
Since $\xi_{s-1}^{2}$ is multiplied by $\tau^{2}$ and $d$ by $(2s-1)/(s-1)$,
\[
\kappa_{\mathrm{DGSEM}}=\Big(\frac{2s-1}{s-1}\Big)^{2}\kappa_{\mathrm{DG}},
\]
so DGSEM is more dissipative than DG at small $|\nu|$ for every $s\ge2$.
Both have $\deg P<s$, so by Proposition~\ref{prop:order} and the uniqueness of Pad\'e approximants, their stability functions are the $[s-1/s]$ and $[s-2/s]$ Pad\'e approximants of $e^{z}$.
For Radau IIA and Lobatto IIIC this is classical~\cite{ehle1969,hairer1996}, for DG in time it is the result of~\cite{lesaint1974,delfour1981}, and for the spatial DG operator it underlies the analyses of~\cite{ainsworth2004,krivodonova2013}; Theorem~\ref{thm:element} derives all of these from the single identity $X=G^{-1}$.

\subsection{\texorpdfstring{Example: $s=3$}{Example: s=3}}
\label{sec:dg-example}

For DG, the orthonormal basis is the Legendre basis $p_0=1$, $p_1=\sqrt3(2x-1)$, $p_2=\hat p_2=\sqrt5(6x^{2}-6x+1)$, so $\tau=1$ and $\rho=\sqrt5$.
For DGSEM, with Lobatto nodes $0,\frac12,1$ and weights $\frac16,\frac23,\frac16$, the basis is $p_0=1$, $p_1=\sqrt3(2x-1)$, $p_2=\sqrt2(6x^{2}-6x+1)=\hat p_2/\tau$, so $\tau=\sqrt{5/2}$ and $\rho=\sqrt2$.
By the definition of $G$,
\[
G_{\mathrm{DG}}=\begin{pmatrix}
1&\sqrt3&\sqrt5\\
-\sqrt3&3&\sqrt{15}\\
\sqrt5&-\sqrt{15}&5
\end{pmatrix},\qquad
G_{\mathrm{DGSEM}}=\begin{pmatrix}
1&\sqrt3&\sqrt2\\
-\sqrt3&3&\sqrt6\\
\sqrt2&-\sqrt6&2
\end{pmatrix},
\]
whose inverses are $X_{\mathrm{IIA}}$ and $X_{\mathrm{IIIC}}$ of Section~\ref{sec:diss-example}, with $d=1/(2\rho^{2})=\frac1{10}$ and $\frac14$, and with $\xi_2=\tau\xi_2^\infty=\sqrt6/12$ for DGSEM.
The two operators differ only through the top basis polynomial, and after inversion only the last coupling and the single diagonal entry change.
The dissipation polynomials are therefore those of Section~\ref{sec:diss-example}, $E_{\mathrm{DG}}(\nu)=\nu^{6}/3600$ and $E_{\mathrm{DGSEM}}(\nu)=\nu^{6}/576$, in agreement with $\kappa_{\mathrm{DGSEM}}=(5/2)^{2}\kappa_{\mathrm{DG}}$.

\subsection{Connection to implicit Runge--Kutta methods}
\label{sec:dg-irk}

As seen, there is a connection regarding the dissipation profiles of these DG methods and the IRK methods. 
With $D_x$ and $t_0$ as in Section~\ref{sec:prelim}, let $L=D_x+B^{-1}t_0t_0^{T}$ be the nodal element operator, so that $G=W^{-1}LW$.
Since $D_x\mathbf 1=0$ and $t_0^{T}\mathbf 1=1$, $L\mathbf 1=B^{-1}t_0$.
For $y'=f(y)$, the SBP-SAT stage equations $D_xu+B^{-1}t_0(t_0^{T}u-y_n)=hf(u)$ therefore read $L(u-y_n\mathbf 1)=hf(u)$, that is,
\[
u=y_n\mathbf 1+h\,L^{-1}f(u),\qquad A=L^{-1},\qquad X=W^{-1}AW=G^{-1}.
\]
The SBP-SAT step is thus the Runge--Kutta method whose coefficient matrix is the inverse of the nodal element operator, and whose transformed matrix $G^{-1}$ has (by Theorem~\ref{thm:element}) the structure of Section~\ref{sec:diss}.
When the nodes include $x=1$, as for Radau and Lobatto quadrature, $t_1=\mathbf e_s$ and $y_{n+1}$ is the last stage, so the method is stiffly accurate.
Using $X\boldsymbol p(0)=\mathbf e_1$ and $\boldsymbol p(1)^{T}=\mathbf e_1^{T}G$, its stability function can be written in two ways,
\begin{equation}\label{eq:RG}
R(z)=\boldsymbol p(1)^{T}(G-zI)^{-1}\boldsymbol p(0)=1+z\,\mathbf e_1^{T}(I-zX)^{-1}\mathbf e_1 .
\end{equation}
The first expression is the transfer from inflow to outflow of one element, and the second is~\eqref{eq:RX}.
In space, the element width $h$ is analogous to the step size, and the same function determines the dispersion relation of the element.

\begin{theorem}\label{thm:bloch}
Consider $u_t+au_x=0$, $a>0$, on a periodic mesh of elements of width $h$, discretized by the upwind SBP-SAT element of Section~\ref{sec:prelim} with inflow from the upwind neighbour.
Every eigenvalue $\lambda$ of the semi-discrete operator whose eigenvector has wavenumber $k$ satisfies
\[
R\!\left(-\frac{\lambda h}{a}\right)=e^{ikh}.
\]
For the eigenvalue $\lambda(k)$ approximating $-iak$,
\[
-\operatorname{Re}\lambda(k)=\frac{a}{2h}\,E(kh)\,\big(1+O(kh)\big),\qquad kh\to0 .
\]
\end{theorem}

\begin{proof}
Scale to $a=h=1$.
First, $-\lambda\notin\sigma(G)$. Otherwise, multiplying $(G+\lambda I)\hat u=e^{-ik}\boldsymbol p(0)\,\boldsymbol p(1)^{T}\hat u$ by a left eigenvector $\ell$ of $G$ for $-\lambda$ gives $(\ell^{T}\boldsymbol p(0))(\boldsymbol p(1)^{T}\hat u)=0$.
Since $X=G^{-1}$ is unreduced tridiagonal, the eigenvectors of $G$ and $G^{T}$ have nonzero first component, so $\ell^{T}\boldsymbol p(0)=\ell^{T}G\mathbf e_1=-\lambda\ell_1\neq0$. Hence $\boldsymbol p(1)^{T}\hat u=0$, and $\hat u$ is an eigenvector of $G$ with $\boldsymbol p(1)^{T}\hat u=\mathbf e_1^{T}G\hat u=-\lambda\hat u_1\neq0$, a contradiction.
For an eigenvector with wavenumber $k$, the inflow of each element is $e^{-ik}$ times its own outflow $\boldsymbol p(1)^{T}\hat u$, so on one element $\lambda\hat u=-G\hat u+e^{-ik}\boldsymbol p(0)\boldsymbol p(1)^{T}\hat u$.
Hence $\hat u=e^{-ik}(G+\lambda I)^{-1}\boldsymbol p(0)\,\big(\boldsymbol p(1)^{T}\hat u\big)$, and applying $\boldsymbol p(1)^{T}$ and cancelling the nonzero scalar $\boldsymbol p(1)^{T}\hat u$ gives $R(-\lambda)=e^{ik}$ by~\eqref{eq:RG}.
For the second statement, write $-\lambda=i\nu+\epsilon$ with $\nu,\epsilon\in\R$, so that $|R(i\nu+\epsilon)|=1$.
Since $R(z)=e^{z}(1+O(z^{2}))$, one has $\operatorname{Re}(R'/R)(i\nu)=1+O(\nu)$, and therefore $\log|R(i\nu+\epsilon)|=\log|R(i\nu)|+\epsilon\,(1+O(|\nu|+|\epsilon|))$.
By~\eqref{eq:delta}, $\log|R(i\nu)|=-\frac12E(\nu)(1+O(\nu))$, so $\epsilon=\frac12E(\nu)(1+O(\nu))$, and $\nu=k+O(k^{3})$ since $R$ has order at least two.
\end{proof}

For DG, the dispersion relation is due to Ainsworth~\cite{ainsworth2004} and Krivodonova and Qin~\cite{krivodonova2013}.
Theorem~\ref{thm:bloch} extends it to every upwind SBP-SAT element, including DGSEM, and identifies the damping of resolved waves with the dissipation polynomial of the corresponding time integrator.
Since the method associated with every such element is maximally flat by Theorem~\ref{thm:element}, resolved waves are damped only at order $(kh)^{2s}$, with the coefficients $\kappa$ of Section~\ref{sec:dg-cases}.
The amplitude loss per step of the time integrator and the damping of the spatial discretization are therefore governed by the same matrix $X=G^{-1}$.

\begin{remark}\label{rem:1d}
The results of this section concern one-dimensional elements with a single inflow boundary at $x=0$ and outflow boundary at $x=1$, as for linear advection with constant $a>0$; the case $a<0$ follows by reflection.
They extend directly to constant-coefficient hyperbolic systems with upwinding in characteristic variables.
They also extend to tensor-product elements on Cartesian meshes, for which the element operator is a Kronecker sum of one-dimensional operators and the dispersion relation of Theorem~\ref{thm:bloch} holds in each coordinate direction.
For general multidimensional elements, variable coefficients, or non-upwind fluxes, the element operator does not have this structure.
In time the setting is always one-dimensional, so the correspondence with implicit Runge--Kutta methods holds for every problem.
\end{remark}

\section{Butterworth Runge--Kutta methods}
\label{sec:optimal}

Maximally flat methods (Section~\ref{sec:diss-flat}) differ in their \emph{damping order} $\deg Q-\deg P$, which governs the damping at large $|\nu|$ through $|R(z)|\sim|z|^{-(\deg Q-\deg P)}$ as $|z|\to\infty$.
Radau IIA and Lobatto IIIC have damping orders $1$ and $2$ from their subdiagonal Pad\'e stability functions.
We now use the structure of Sections~\ref{sec:diss} and~\ref{sec:dg} to construct, for each order $2r$ and number of stages $s>r$, the maximally flat method of largest damping order.
We call these the \emph{Butterworth Runge--Kutta methods}, $\mathrm{Butterworth}(r,s)$.

In simple terms, the leading $r\times r$ block of $X$ is taken from exact integration, which gives order $2r$ (Proposition~\ref{prop:order}).
All dissipation is placed on the last basis polynomial, which gives maximal flatness (Corollary~\ref{cor:flat}).
The remaining entries are chosen to minimize $\deg P$.

\subsection{Definition}
\label{sec:optimal-def}

\begin{definition}\label{def:madrk}
For $1\le r<s$, the transformed matrix of $\mathrm{Butterworth}(r,s)$ satisfies Assumption~\ref{ass} with $\xi_k=\xi_k^\infty$ for $k=1,\dots,r-1$, $D=d\,\mathbf e_s\mathbf e_s^{T}$ with $d>0$, and $\xi_r,\dots,\xi_{s-1}>0$ and $d$ chosen such that $\deg P=r-1$.
\end{definition}

The $s-r+1$ unknowns are matched by the $s-r+1$ conditions that the coefficients of $z^{r},\dots,z^{s}$ in $P$ vanish.
By Proposition~\ref{prop:order} and Corollary~\ref{cor:flat}, $\mathrm{Butterworth}(r,s)$ has order $2r$, is algebraically stable and maximally flat, and has damping order $s-r+1$.
This damping order is optimal for the given stage count.
An A-stable approximation of order $p$ with numerator degree $m$ satisfies $p\le2m+2$~\cite{wanner1978}, so order $2r$ forces $\deg P\ge r-1$.

\subsection{Parametrization}
\label{sec:optimal-param}

We write the free entries in terms of $a_1,\dots,a_s>0$,
\begin{equation}\label{eq:aparam}
\xi_k=\frac{1}{2\sqrt{a_ka_{k+1}}}\quad(k=1,\dots,s-1),\qquad d=\frac{1}{2a_s}.
\end{equation}
Exact integration corresponds to $a_k=2k-1$, so the order condition fixes $a_k=2k-1$ for $k\le r$.
By Corollary~\ref{cor:flat}, the dissipation polynomial is then
\[
E(\nu)=\frac{\nu^{2s}}{4^{\,s-1}(a_1\cdots a_s)^{2}} .
\]

\begin{lemma}\label{lem:null}
With~\eqref{eq:aparam} and $a_1=1$, let $M=X-\mathbf e_1\mathbf e_1^{T}$, $w=(\sqrt{a_k})_{k=1}^{s}$ and $u=\big((-1)^{k-1}\sqrt{a_k}\big)_{k=1}^{s}$.
Then $w^{T}M=0$, $Mu=0$ and $X^{T}w=\mathbf e_1$.
Hence the coefficient of $z^{s}$ in $P$ vanishes, and that of $z^{s-1}$ vanishes if and only if
\begin{equation}\label{eq:altsum}
\sum_{k=1}^{s}(-1)^{k-1}a_k=0 .
\end{equation}
\end{lemma}

\begin{proof}
Each component of $w^{T}M$ reduces to $\mp\frac1{2\sqrt{a_j}}\pm\frac1{2\sqrt{a_j}}=0$ by~\eqref{eq:aparam}, the boundary components using $a_1=1$ and $d=1/(2a_s)$. Same for $Mu$.
By~\eqref{eq:RX}, the coefficient of $z^{s}$ in $P$ is $\pm\det M=0$.
Since $M$ is unreduced tridiagonal, its null space is one-dimensional, so since $\operatorname{range}M=w^{\perp}$, zero is a double eigenvalue, equivalently the coefficient of $z^{s-1}$ vanishes, if and only if $w^{T}u=0$.
\end{proof}

The conditions of Definition~\ref{def:madrk} thus reduce to~\eqref{eq:altsum} and the vanishing of the coefficients of $z^{r},\dots,z^{s-2}$ in $P$.
This gives $s-r$ polynomial equations in $a_{r+1},\dots,a_s$.

\begin{proposition}\label{prop:explicit}
Let $m=r(r+1)/2$.
\begin{enumerate}
\item[(i)] For $s=r+1$, $a_{r+1}=r$, and $\mathrm{Butterworth}(s-1,s)$ is Lobatto IIIC (Corollary~\ref{cor:dg}).
\item[(ii)] For $s=r+2$, $a_{r+1}=r+\sqrt m$ and $a_{r+2}=\sqrt m$.
\item[(iii)] For $r=1$, $a_k=\sin\theta_k/\sin\theta_1$ with $\theta_k=\frac{(2k-1)\pi}{2s}$, and $|R(i\nu)|^{2}=1/(1+(\sigma\nu)^{2s})$ with $\sigma=\sin\frac{\pi}{2s}$.
\end{enumerate}
\end{proposition}

Case (i) is~\eqref{eq:altsum} alone, and case (ii) is proved below.
Case (iii) is the Butterworth case of Remark~\ref{rem:butterworth}: here $P\equiv1$, order two fixes $\kappa=\sigma^{2s}$, and the $a_k$ are the classical element values of the Butterworth ladder~\cite{cauer1958}.
For $s=r+3$ the system reduces to a quartic.
For $s-r\ge4$ it is solved numerically, and a general existence proof remains open.
Table~\ref{tab:madrk} lists the first members; $\mathrm{Butterworth}(2,4)$, for example, has order $4$ like three-stage Lobatto IIIC, but damping order $3$ instead of $2$.

\begin{proof}[Proof of (ii)]
By Lemma~\ref{lem:null}, the coefficient of $z^{r}=z^{s-2}$ in $P$ vanishes if and only if zero is an eigenvalue of $M$ of algebraic multiplicity at least three.
Since $w^{T}u=0$, there is $y$ with $My=u$, unique up to multiples of $u$, and the multiplicity is at least three if and only if $y\in\operatorname{range}M=w^{\perp}$.
Writing $y_k=(-1)^{k-1}\sqrt{a_k}\,g_k$, the rows of $My=u$ reduce by~\eqref{eq:aparam} to $g_2-g_1=2a_1$, $g_{k+1}-g_{k-1}=2a_k$ for $2\le k\le s-1$, and $g_s-g_{s-1}=2a_s$, and $w^{T}y=\sum_k(-1)^{k-1}a_kg_k$.
With $g_1=0$ and $a_k=2k-1$ for $k\le r$, one has $g_k=k(k-1)$ for $k\le r+1$ and $g_{r+2}=r(r-1)+2a_{r+1}$.
By~\eqref{eq:altsum}, $a_{r+1}=r+a_{r+2}$, and since $\sum_{k=1}^{r}(-1)^{k-1}(2k-1)k(k-1)=(-1)^{r-1}(r^{3}-r)$, this gives $w^{T}y=2(-1)^{r}(m-a_{r+2}^{2})$.
\end{proof}

\begin{table}[ht]
\caption{First members of $\mathrm{Butterworth}(r,s)$.}
\label{tab:madrk}
\renewcommand{\arraystretch}{1.3}
\begin{tabular}{lllll}
\toprule
$(r,s)$ & $a$ & order & damping order & $E(\nu)$\\
\midrule
$(1,2)$ & $(1,1)$ & $2$ & $2$ & $\frac14\,\nu^{4}$\\
$(1,3)$ & $(1,2,1)$ & $2$ & $3$ & $\frac1{64}\,\nu^{6}$\\
$(1,4)$ & $(1,1+\sqrt2,1+\sqrt2,1)$ & $2$ & $4$ & $\frac{17-12\sqrt2}{64}\,\nu^{8}$\\
$(2,3)$ & $(1,3,2)$ & $4$ & $2$ & $\frac1{576}\,\nu^{6}$\\
$(2,4)$ & $(1,3,2+\sqrt3,\sqrt3)$ & $4$ & $3$ & $\frac{7-4\sqrt3}{1728}\,\nu^{8}$\\
$(3,4)$ & $(1,3,5,3)$ & $6$ & $2$ & $\frac1{129600}\,\nu^{8}$\\
\bottomrule
\end{tabular}
\end{table}

\subsection{Butcher tableau}
\label{sec:optimal-tableau}

A tableau is obtained by choosing a quadrature $(c,b)$ and setting $A=WXW^{T}B$.
Since $b^{T}=\mathbf e_1^{T}W^{T}B$, the method is stiffly accurate exactly when $\boldsymbol p(c_s)^{T}X=\mathbf e_1^{T}$.
By Lemma~\ref{lem:null}, this holds if the orthonormal polynomials satisfy $p_{k-1}(1)=\sqrt{a_k}$, and the quadrature is chosen accordingly.
Let $\gamma_k=\sum_{j=1}^{k}(-1)^{k-j}a_j$, so that $\gamma_k=k$ for $k\le r$ and $\gamma_s=0$ by~\eqref{eq:altsum}.
Let $T$ be the symmetric tridiagonal matrix with diagonal $\frac12$ and off-diagonal entries $\gamma_k\xi_k$.
The nodes $c$ are the eigenvalues of $T$, and the weights $b_i$ are the squared first components of its normalized eigenvectors.

\begin{theorem}\label{thm:tableau}
Assume $\gamma_k\neq0$ for $k<s$. Then $\mathrm{Butterworth}(r,s)$ with this quadrature
\begin{enumerate}
\item[(a)] is stiffly accurate, with $c_s=1$;
\item[(b)] has nodes symmetric about $\frac12$, with $c_1=0$, and $b_1=b_s=1/\sum_ka_k$;
\item[(c)] has stage order $r$;
\item[(d)] has $BA+A^{T}B-bb^{T}=2d\,uu^{T}$ with $u=BW\mathbf e_s$, of rank one.
\end{enumerate}
\end{theorem}

\begin{proof}
(a) At $x=1$, the three-term recurrence of $T$ with $p_{k-1}(1)=\sqrt{a_k}$ reduces to $\gamma_k=a_k-\gamma_{k-1}$, and closes because $\gamma_s=0$; stiff accuracy then follows from $X^{T}w=\mathbf e_1$.
(b) $T-\frac12I$ has zero diagonal, so its spectrum is symmetric, and the weight at $x=1$ is $1/\sum_kp_k(1)^{2}$.
(c) Since $(c,b)$ is the Gauss quadrature of $T$, $\sum_ib_ic_i^{k}=\mathbf e_1^{T}T^{k}\mathbf e_1$, and for $k\le2r-1$ this involves only the entries $\gamma_j\xi_j=j\xi_j^\infty$, $j\le r-1$, of the Legendre Jacobi matrix on $[0,1]$.
Hence the quadrature is exact to degree $2r-1$, $p_k=\hat p_k$ for $k\le r-1$, and $\hat p_r=\tau_rp_r$ with $\tau_r=\gamma_r\xi_r/(r\xi_r^\infty)=\xi_r/\xi_r^\infty$ by comparing leading coefficients.
By the expansion of $\mathcal J\hat p_{j-1}$ in Section~\ref{sec:prelim}, column $j$ of $X$ is the coefficient vector of $\mathcal Jp_{j-1}$ for $j\le r$, which is $C(r)$.
(d) follows from $N=2d\,\mathbf e_s\mathbf e_s^{T}$.
\end{proof}

For $s=r+1$ these are the properties of Lobatto IIIC, including $b_1=1/(s(s-1))$.
$\mathrm{Butterworth}(r,s)$ thus keeps the Lobatto structure (endpoint nodes, stiff accuracy, rank-one $M$) while decoupling the order $2r$ from the number of stages, the additional stages raising the damping order.
If $\gamma_k>0$ for all $k<s$, the nodes lie in $[0,1]$. This holds for $r=1$ and $s-r\le3$, and is checked numerically for computed members.

\begin{remark}\label{rem:madrk-element}
The correspondence of Section~\ref{sec:dg} may also hold in reverse.
With the quadrature of Theorem~\ref{thm:tableau}, $G=X^{-1}$ satisfies $G\mathbf e_1=\boldsymbol p(0)$, $\mathbf e_1^{T}G=\boldsymbol p(1)^{T}$ and $G+G^{T}=\boldsymbol p(0)\boldsymbol p(0)^{T}+\boldsymbol p(1)\boldsymbol p(1)^{T}$, and is therefore an upwind SBP-SAT element.
The second identity is $X^{T}w=\mathbf e_1$ from Lemma~\ref{lem:null}.
The first follows from the symmetry of the nodes, and the third from $X+X^{T}=\mathbf e_1\mathbf e_1^{T}+2d\,\mathbf e_s\mathbf e_s^{T}$ and $X^{T}w=\mathbf e_1$, which give $Xw=2d\sqrt{a_s}\,\mathbf e_s$ and hence $X\boldsymbol p(1)\boldsymbol p(1)^{T}X^{T}=2d\,\mathbf e_s\mathbf e_s^{T}$.
By Theorem~\ref{thm:bloch}, the $\mathrm{Butterworth}(r,s)$ element has dispersion error of order $(kh)^{2r}$ and damps resolved waves at order $(kh)^{2s}$, with the strongest damping near the grid scale that its order allows.
Since $C(r)$ holds, $D_x$ is exact for polynomials of degree at most $r$, and the solution converges at order $r+1$.
For $r=s-1$ this is DGSEM, while for $r<s-1$ the element trades pointwise accuracy for stronger damping near the grid scale.
\end{remark}

\subsection{Examples}
\label{sec:optimal-examples}

\subsubsection{\texorpdfstring{$\mathrm{Butterworth}(1,3)$}{Butterworth(1,3)}}
From $a=(1,2,1)$ and~\eqref{eq:aparam}, $\xi_1=\xi_2=\frac{\sqrt2}{4}$ and $d=\frac12$, so
\[
X=\begin{pmatrix}
\frac12 & -\frac{\sqrt2}{4} & 0\\[2pt]
\frac{\sqrt2}{4} & 0 & -\frac{\sqrt2}{4}\\[2pt]
0 & \frac{\sqrt2}{4} & \frac12
\end{pmatrix},\qquad
R(z)=\frac{1}{\big(1-\frac z2\big)\big(1-\frac z2+\frac{z^{2}}4\big)}=\frac{1}{1-z+\frac{z^{2}}{2}-\frac{z^{3}}{8}} .
\]
The poles $2$ and $1\pm i\sqrt3$ lie on the circle $|z|=2=1/\sigma$, and $|R(i\nu)|^{2}=1/(1+\nu^{6}/64)$, the third-order Butterworth response of Proposition~\ref{prop:explicit}(iii).
Here $\gamma=(1,1,0)$, and the quadrature of Theorem~\ref{thm:tableau} has nodes $c=(0,\frac12,1)$ and weights $b=(\frac14,\frac12,\frac14)$, with $\boldsymbol p(1)=(1,\sqrt2,1)$.
The resulting tableau is
\[
\begin{array}{c|ccc}
0 & \frac14 & -\frac12 & \frac14\\[2pt]
\frac12 & \frac14 & \frac12 & -\frac14\\[2pt]
1 & \frac14 & \frac12 & \frac14\\[2pt]
\hline
 & \frac14 & \frac12 & \frac14
\end{array}
\]
which is stiffly accurate, has order $2$, stage order $1$, damping order $3$, and $E(\nu)=\nu^{6}/64$.

\subsubsection{\texorpdfstring{$\mathrm{Butterworth}(2,4)$}{Butterworth(2,4)}}
From $a=(1,3,2+\sqrt3,\sqrt3)$,
\[
X=\begin{pmatrix}
\frac12 & -\xi_1 & & \\
\xi_1 & 0 & -\xi_2 & \\
 & \xi_2 & 0 & -\xi_3\\
 & & \xi_3 & \frac{\sqrt3}{6}
\end{pmatrix},\qquad
\xi_1=\frac{\sqrt3}{6},\quad
\xi_2=\frac{3\sqrt2-\sqrt6}{12},\quad
\xi_3=\frac{\sqrt3-1}{2\sqrt2\,\sqrt[4]{3}} ,
\]
so that $\xi_1=\xi_1^\infty$, while $\xi_2\approx0.1494$ and $\xi_3\approx0.1967$ differ from the Legendre values.
The stability function is
\[
R(z)=\frac{1+\frac{3-\sqrt3}{6}z}{1-\frac{3+\sqrt3}{6}z+\frac{\sqrt3}{6}z^{2}+\frac{1-\sqrt3}{12}z^{3}+\frac{2\sqrt3-3}{72}z^{4}},
\]
of order $4$ and damping order $3$, with $E(\nu)=\frac{7-4\sqrt3}{1728}\,\nu^{8}$.
The quadrature of Theorem~\ref{thm:tableau} has nodes $c=\big(0,\frac12-\xi_3,\frac12+\xi_3,1\big)\approx(0,0.3033,0.6967,1)$ and weights $b=\big(\frac{3-\sqrt3}{12},\frac{3+\sqrt3}{12},\frac{3+\sqrt3}{12},\frac{3-\sqrt3}{12}\big)$.
Compared with three-stage Lobatto IIIC, which has the same order, $\mathrm{Butterworth}(2,4)$ uses one more stage to raise the damping order from $2$ to $3$ while remaining maximally flat.

\subsection{Potential uses}
\label{sec:optimal-uses}

In time, $\mathrm{Butterworth}(r,s)$ is suited to problems in which the stiff components are repeatedly excited and must be removed within a step.
Examples include nonsmooth or inconsistent initial data, restarts after events, discontinuous forcing, and singularly perturbed problems.
For smooth stiff problems, Radau IIA would still be preferable at equal cost.
In space, the $\mathrm{Butterworth}$ element of Remark~\ref{rem:madrk-element} provides energy-stable upwind dissipation concentrated at the grid scale.
More generally, the construction shows how Sections~\ref{sec:diss} and~\ref{sec:dg} serve as a design tool.
Accuracy is prescribed by the leading block of $X$, dissipation by its diagonal, and the remaining entries are free to optimize a chosen property.

\section{\texorpdfstring{Families parameterized by $\rho_\infty$}{Families parameterized by rho infinity}}
\label{sec:rho}

In structural dynamics, the generalized-$\alpha$ method~\cite{chung1993} is parameterized by the spectral radius at infinity, $\rho_\infty\in[0,1]$, which lets the user choose between full damping of the highest frequencies ($\rho_\infty=0$) and no numerical dissipation ($\rho_\infty=1$).
The structure of Section~\ref{sec:diss} provides the same control directly through the single entry $d_s$.
For Legendre couplings this is the classical family of algebraically stable methods of order $2s-1$ obtained by adding a diagonal entry $d_s$ to the transformed matrix of Gauss--Legendre~\cite[Sec.~IV.5]{hairer1996}, with $d_s=0$ recovering Gauss--Legendre and $d_s=1/(2(2s-1))$ the $X$-matrix of Radau IIA. We parametrize it explicitly by $\rho_\infty$, relate it to the $\rho_\infty$-parameterized time-discontinuous Galerkin methods of~\cite{bottasso2005}, and extend the same construction to Lobatto IIIC and $\mathrm{Butterworth}$.
With the off-diagonal entries of $X$ fixed, $d_s$ sets both the damping at infinity and the strength of the damping of resolved modes, while the order and the onset $\nu^{2s}$ of the damping are unaffected.

\subsection{Damping at infinity}
\label{sec:rho-general}

\begin{proposition}\label{prop:rho}
Let $X$ satisfy Assumption~\ref{ass} with $D=d_s\mathbf e_s\mathbf e_s^{T}$, $d_s\ge0$, and fixed $\xi_1,\dots,\xi_{s-1}$.
Define $a_1=1$, $a_{k+1}=1/(4\xi_k^{2}a_k)$ as in~\eqref{eq:aparam}, and $d^{*}=1/(2a_s)$.
Then the order of the method is the same for all $d_s>0$, $E(\nu)=2d_s(\xi_1\cdots\xi_{s-1})^{2}\nu^{2s}$, and
\[
R(\infty)=(-1)^{s}\,\frac{d^{*}-d_s}{d^{*}+d_s}.
\]
\end{proposition}

\begin{proof}
For $d_s>0$ the method is maximally flat, so its order is at most $2s-1$ since $E=O(\nu^{p+1})$. The moments $\mathbf e_1^{T}X^{k}\mathbf e_1$ with $k\le2s-2$ do not involve $d_s$, since a closed path of length $k$ from index $1$ that uses $X_{ss}$ requires $k\ge2s-1$. The order thus is independent of $d_s>0$, and $E$ is given by Corollary~\ref{cor:flat}.
By~\eqref{eq:RX}, $R(\infty)=\det(X-\mathbf e_1\mathbf e_1^{T})/\det X$, and expanding both determinants along the last row shows that each is affine in $d_s$, so $R(\infty)$ is a M\"obius function of $d_s$.
For $d_s=0$, $X-\mathbf e_1\mathbf e_1^{T}=-X^{T}$, so $R(\infty)=(-1)^{s}$.
As $d_s\to\infty$, the same argument for the leading $(s-1)\times(s-1)$ block gives $(-1)^{s-1}$.
At $d_s=d^{*}$, $R(\infty)=0$ by Lemma~\ref{lem:null}.
\end{proof}

Since $R(\infty)$ decreases monotonically in modulus from $1$ at $d_s=0$ to $0$ at $d_s=d^{*}$, the choice
\begin{equation}\label{eq:drho}
d_s=d^{*}\,\frac{1-\rho_\infty}{1+\rho_\infty},\qquad \rho_\infty\in[0,1],
\end{equation}
gives $|R(\infty)|=\rho_\infty$ and
\[
E(\nu)=\frac{1-\rho_\infty}{1+\rho_\infty}\,E^{*}(\nu),
\]
where $E^{*}$ is the dissipation polynomial at $d_s=d^{*}$.
A single parameter thus scales the damping of resolved modes and fixes the damping at infinity, while the dissipation onset $\nu^{2s}$, fixed by the position of the diagonal entry (Theorem~\ref{thm:E}), and the order are unchanged.
Values $d_s>d^{*}$ are also admissible, but they increase the damping of resolved modes while decreasing the damping at infinity, and are not particularly useful.

\subsection{A Radau family}
\label{sec:rho-radau}

For Legendre couplings, $\xi_k=\xi_k^\infty$ for $k=1,\dots,s-1$, one has $a_k=2k-1$ and $d^{*}=1/(2(2s-1))$, the diagonal entry of Radau IIA.

\begin{definition}\label{def:radau-rho}
For $\rho_\infty\in[0,1]$, $\mathrm{Radau}(\rho_\infty)$ is the method whose transformed matrix satisfies Assumption~\ref{ass} with $\xi_k=\xi_k^\infty$ for $k=1,\dots,s-1$ and $D=d_s\mathbf e_s\mathbf e_s^{T}$, with $d_s$ given by~\eqref{eq:drho} and $d^{*}=1/(2(2s-1))$.
\end{definition}

By Proposition~\ref{prop:rho}, $\mathrm{Radau}(\rho_\infty)$ has order $2s-1$ for $\rho_\infty<1$ (and order $2s$ at $\rho_\infty=1$, where its stability function is that of Gauss--Legendre), is algebraically stable, maximally flat for $\rho_\infty<1$, and has $|R(\infty)|=\rho_\infty$.
Its transformed matrix is that family of~\cite[Sec.~IV.5]{hairer1996}, written so that $|R(\infty)|=\rho_\infty$ and $E$ scales by $(1-\rho_\infty)/(1+\rho_\infty)$; since $R$ depends only on $X$, the stability function coincides with Hairer and Wanner's for every $\rho_\infty$.
A tableau is obtained from the Radau quadrature as $A=WXW^{T}B$. It is stiffly accurate only for $\rho_\infty=0$.
Since $R(\infty)$ has the sign $(-1)^{s}$, stiff modes alternate in sign from step to step for odd $s$, and decay by the factor $\rho_\infty$ per step.

\begin{example}\label{ex:radau-rho}
For $s=2$, $d_2=\frac{1-\rho_\infty}{6(1+\rho_\infty)}$, and~\eqref{eq:RX} gives
\[
R(z)=\frac{1+\big(\frac12-d_2\big)z+\big(\frac1{12}-\frac{d_2}2\big)z^{2}}{1-\big(\frac12+d_2\big)z+\big(\frac1{12}+\frac{d_2}2\big)z^{2}},\qquad
E(\nu)=\frac{1-\rho_\infty}{36(1+\rho_\infty)}\,\nu^{4}.
\]
With the Radau nodes $c=(\frac13,1)$ and weights $b=(\frac34,\frac14)$, the tableau is
\[
\begin{array}{c|cc}
\frac13 & \dfrac{5+4\rho_\infty}{12(1+\rho_\infty)} & -\dfrac{1}{12(1+\rho_\infty)}\\[8pt]
1 & \dfrac{3+4\rho_\infty}{4(1+\rho_\infty)} & \dfrac{1}{4(1+\rho_\infty)}\\[6pt]
\hline
 & \frac34 & \frac14
\end{array}
\]
which is the two-stage Radau IIA method for $\rho_\infty=0$ and has order $3$ for $\rho_\infty\in[0,1)$ and $|R(\infty)|=\rho_\infty$.
\end{example}

\subsection{Other families}
\label{sec:rho-other}

Proposition~\ref{prop:rho} applies equally to the couplings of Lobatto IIIC and of $\mathrm{Butterworth}(r,s)$, whose diagonal entries are the values $d^{*}$ of their own families.
These give $\rho_\infty$-families of order $2s-2$ and $2r$ that end in non-dissipative methods at $\rho_\infty=1$.
At $\rho_\infty=0$, however, $d_s=d^{*}$ also makes the higher coefficients of $P$ vanish, which gives the damping orders $2$ and $s-r+1$ of Lobatto IIIC and $\mathrm{Butterworth}$.
For $\rho_\infty>0$ these damping orders are lost.
Whenever $\rho_\infty>0$ is desired, $\mathrm{Radau}(\rho_\infty)$, which has the highest order among these families for a given number of stages, is therefore the natural choice.
Radau IIA, Lobatto IIIC and $\mathrm{Butterworth}(r,s)$ are thus the L-stable members of one-parameter families of maximally flat methods, each singled out by its diagonal entry $d^{*}$.

\section{Conclusion}
\label{sec:concl}

The dissipation of an implicit Runge--Kutta method is governed by the diagonal of its transformed matrix, while the skew-symmetric couplings determine how strongly each frequency reaches the damped components.
Under Assumption~\ref{ass}, this yields an exact formula for the dissipation polynomial, a characterization of maximal flatness, and a separation between order (leading block of $X$) and damping (diagonal of $X$).
The same matrix is the inverse of an upwind SBP-SAT element operator, and thus Radau IIA and Lobatto IIIC appear as the time integrators associated with DG and DGSEM. The spatial dissipation of those elements is the dissipation polynomial of the corresponding method.
This connection to dissipation can then be used for the design of implicit methods, resulting in the proposed Butterworth Runge--Kutta methods $\mathrm{Butterworth}$ 
and the $\rho_\infty$-parameterized families of methods.

Several directions follow naturally and are left for future work.
Different placements of the diagonal entries give dissipation profiles that are not maximally flat, with earlier onset of damping at the cost of resolved modes. The formula of Theorem~\ref{thm:E} makes such profiles explicit and comparable.
The equivalence $X=G^{-1}$ can be used to design DG and SBP-SAT elements with prescribed spatial dissipation, including elements associated with $\mathrm{Butterworth}$ or with a chosen $\rho_\infty$.
Existence and uniqueness of $\mathrm{Butterworth}(r,s)$ for $s-r\ge4$, efficient implementations, and numerical comparisons on stiff and wave problems remain open.
Extensions beyond Assumption~\ref{ass}, and to multidimensional or variable-coefficient spatial operators, would widen the range of applications for the dissipation classification of this work.

\section*{Acknowledgments}
The author thanks Jesse Chan for all of his valuable support and discussions on SBP, DG, and DGSEM methods.


\begin{thebibliography}{10}

\bibitem{ainsworth2004}
M.~Ainsworth.
\newblock Dispersive and dissipative behaviour of high order discontinuous
  {G}alerkin finite element methods.
\newblock {\em J. Comput. Phys.}, 198(1):106--130, 2004.

\bibitem{boom2015}
P.~D. Boom and D.~W. Zingg.
\newblock High-order implicit time-marching methods based on generalized
  summation-by-parts operators.
\newblock {\em SIAM J. Sci. Comput.}, 37(6):A2682--A2709, 2015.

\bibitem{bottasso2005}
C.~L. Bottasso, O.~A. Bauchau, and L.~Trainelli.
\newblock A general order-consistent time-discontinuous {Galerkin} method with
  tunable numerical dissipation.
\newblock {\em Comput. Methods Appl. Mech. Engrg.}, 194(21--24):2597--2624,
  2005.

\bibitem{burrage1979}
K.~Burrage and J.~C. Butcher.
\newblock Stability criteria for implicit {R}unge--{K}utta methods.
\newblock {\em SIAM J. Numer. Anal.}, 16(1):46--57, 1979.

\bibitem{butterworth1930}
S.~Butterworth.
\newblock On the theory of filter amplifiers.
\newblock {\em Wireless Engineer}, 7:536--541, 1930.

\bibitem{canuto2006}
C.~Canuto, M.~Y. Hussaini, A.~Quarteroni, and T.~A. Zang.
\newblock {\em Spectral Methods: Fundamentals in Single Domains}.
\newblock Springer, Berlin, 2006.

\bibitem{cauer1958}
W.~Cauer.
\newblock {\em Synthesis of Linear Communication Networks}.
\newblock McGraw--Hill, New York, 1958.

\bibitem{chung1993}
J.~Chung and G.~M. Hulbert.
\newblock A time integration algorithm for structural dynamics with improved
  numerical dissipation: the generalized-$\alpha$ method.
\newblock {\em J. Appl. Mech.}, 60(2):371--375, 1993.

\bibitem{fernandez2014}
D.~C. Del Rey~Fern{\'a}ndez, J.~E. Hicken, and D.~W. Zingg.
\newblock Review of summation-by-parts operators with simultaneous
  approximation terms for the numerical solution of partial differential
  equations.
\newblock {\em Comput. Fluids}, 95:171--196, 2014.

\bibitem{delfour1981}
M.~Delfour, W.~Hager, and F.~Trochu.
\newblock Discontinuous {G}alerkin methods for ordinary differential equations.
\newblock {\em Math. Comp.}, 36(154):455--473, 1981.

\bibitem{ehle1969}
B.~L. Ehle.
\newblock On {P}ad\'e approximations to the exponential function and {A}-stable
  methods for the numerical solution of initial value problems.
\newblock Research Report CSRR 2010, University of Waterloo, 1969.

\bibitem{gassner2013}
G.~J. Gassner.
\newblock A skew-symmetric discontinuous {G}alerkin spectral element
  discretization and its relation to {SBP-SAT} finite difference methods.
\newblock {\em SIAM J. Sci. Comput.}, 35(3):A1233--A1253, 2013.

\bibitem{hairer1984}
E.~Hairer and H.~T{\"u}rke.
\newblock The equivalence of {B}-stability and {A}-stability.
\newblock {\em BIT}, 24(4):520--528, 1984.

\bibitem{hairer1981}
E.~Hairer and G.~Wanner.
\newblock Algebraically stable and implementable {R}unge--{K}utta methods of
  high order.
\newblock {\em SIAM J. Numer. Anal.}, 18(6):1098--1108, 1981.

\bibitem{hairer1996}
E.~Hairer and G.~Wanner.
\newblock {\em Solving Ordinary Differential Equations {II}: Stiff and
  Differential-Algebraic Problems}.
\newblock Springer, Berlin, 2 edition, 1996.

\bibitem{hulme1972}
B.~L. Hulme.
\newblock One-step piecewise polynomial {G}alerkin methods for initial value
  problems.
\newblock {\em Math. Comp.}, 26(118):415--426, 1972.

\bibitem{krivodonova2013}
L.~Krivodonova and R.~Qin.
\newblock An analysis of the spectrum of the discontinuous {G}alerkin method.
\newblock {\em Appl. Numer. Math.}, 64:1--18, 2013.

\bibitem{lesaint1974}
P.~Lesaint and P.-A. Raviart.
\newblock On a finite element method for solving the neutron transport
  equation.
\newblock In C.~de~Boor, editor, {\em Mathematical Aspects of Finite Elements
  in Partial Differential Equations}, pages 89--123. Academic Press, New York,
  1974.

\bibitem{lundquist2014}
T.~Lundquist and J.~Nordstr{\"o}m.
\newblock The {SBP-SAT} technique for initial value problems.
\newblock {\em J. Comput. Phys.}, 270:86--104, 2014.

\bibitem{nordstrom2013}
J.~Nordstr{\"o}m and T.~Lundquist.
\newblock Summation-by-parts in time.
\newblock {\em J. Comput. Phys.}, 251:487--499, 2013.

\bibitem{svard2014}
M.~Sv{\"a}rd and J.~Nordstr{\"o}m.
\newblock Review of summation-by-parts schemes for initial--boundary-value
  problems.
\newblock {\em J. Comput. Phys.}, 268:17--38, 2014.

\bibitem{wanner1978}
G.~Wanner, E.~Hairer, and S.~P. N{\o}rsett.
\newblock Order stars and stability theorems.
\newblock {\em BIT}, 18(4):475--489, 1978.

\end{thebibliography}
\end{document}